\documentclass[a4paper,11pt]{article}
\usepackage[margin=27mm,top=25mm,bottom=26mm]{geometry}
\usepackage{amsmath,amssymb,amsthm,mathtools,microtype}
\usepackage[bookmarksnumbered,hidelinks]{hyperref}
\hypersetup{pdftitle={A nearly linear bound for the intersection spectrum of 3-chromatic intersecting hypergraphs},pdfauthor={Kaizhe Chen}}
\newtheorem{theorem}{Theorem}
\newtheorem{lemma}[theorem]{Lemma}
\theoremstyle{remark}
\newtheorem*{remark}{Remark}
\newcommand{\F}{\mathcal F}
\newcommand{\E}{\mathbb E}
\newcommand{\Prob}{\mathbb P}
\newcommand{\norm}[1]{\lVert #1\rVert}
\title{A nearly linear bound for the intersection spectrum of 3-chromatic intersecting hypergraphs}
\author{Kaizhe Chen\thanks{Department of Mathematics, Princeton University, Princeton, USA. Email: kc8556@princeton.edu}}
\date{}

\begin{document}
\maketitle

\begin{abstract}
The intersection spectrum of a hypergraph $H$ is the set of all $|E\cap F|$ for distinct edges $E$ and $F$ of $H$.
For $k$-uniform 3-chromatic intersecting hypergraphs, Erd\H{o}s and Lov\'asz proved that the intersection spectrum has size at least three for sufficiently large $k$ and conjectured that the size tends to infinity with $k$.
Buci\'c, Glock, and Sudakov solved this conjecture by proving a lower bound of order $\sqrt{k}/\log k$.
In this note, we improve the lower bound to $\Omega(k/\log k)$.
\end{abstract}

\section{Introduction}\label{sec:intro}

A hypergraph has \emph{property B} if its vertices can be colored red and blue so that every edge contains both colors.
The terminology goes back to Miller~\cite{Miller1,Miller2} and the work of Bernstein~\cite{Bernstein} on infinite families of sets.
For finite families, Erd\H{o}s and Hajnal~\cite{EH} asked for the least number $m(k)$ of edges in a $k$-uniform hypergraph without property B.

A uniformly random red-blue coloring makes each $k$-set monochromatic with probability $2^{1-k}$.
This gives the lower bound $m(k)\ge 2^{k-1}$ of Erd\H{o}s~\cite{E63}, who also proved that $m(k)=O(k^2 2^k)$~\cite{E64}.
In particular, $m(k)^{1/k}\to2$.
The lower bound has since been improved several times, and various explicit constructions are known~\cite{AM,Beck77,Beck78,Gebauer,Pluhar,Schmidt,Spencer}.
The best known lower bound, $m(k)=\Omega(2^k\sqrt{k/\log k})$, is due to Radhakrishnan and Srinivasan~\cite{RS} (see also~\cite{CK}).
For more on property B, see~\cite{AS,RC}.

In their paper introducing the local lemma, Erd\H{o}s and Lov\'asz~\cite{EL} studied the same problem for \emph{intersecting} hypergraphs, in which any two edges meet.
For background on intersecting families, see, e.g.,~\cite{FT}.
Suppose that $H$ is a $k$-uniform intersecting hypergraph with $k\ge2$.
If $E$ is an edge of $H$, coloring $E$ red and its complement blue leaves $E$ as the only monochromatic edge.
Giving a single vertex of $E$ a third color yields a proper coloring.
Thus, $H$ fails to have property B if and only if it is 3-chromatic.

Every edge of an intersecting hypergraph is a \emph{cover}, that is, a set meeting all edges.
If $H$ is also $k$-uniform and not 2-colorable, every cover contains an edge, since otherwise the cover and its complement would give a proper 2-coloring.\footnote{We will use this simple observation in the proof of the main theorem.}
In particular, the minimum size of a cover is $k$.
Kahn~\cite{Kahn92,Kahn94} showed that $O(k)$ edges suffice if one replaces non-2-colorability by this covering condition, answering a question of Erd\H{o}s and Lov\'asz~\cite{EL}.

For a hypergraph $H$, its \emph{intersection spectrum} $I(H)$ is defined as the set of all intersection sizes $|E \cap F|$ of distinct edges $E,F \in E(H)$.
For every $k\ge2$, a $k$-uniform hypergraph can fail to have property B even if its spectrum is just $\{0,1\}$.
Indeed, take the $(k-1)$-subsets of a sufficiently large set as vertices, with the $(k-1)$-subsets of each $k$-set forming an edge.
Distinct edges meet in at most one vertex, and Ramsey's theorem~\cite{Ramsey} guarantees a monochromatic edge in every 2-coloring.

Determining the minimum size of the spectrum is considerably more difficult for intersecting hypergraphs.
Let $i(k)$ denote the minimum of $|I(H)|$ over all $k$-uniform 3-chromatic intersecting hypergraphs $H$.
For $k$ a positive power of three, the iterated Fano plane construction in~\cite{EL} has $7^{(k-1)/2}$ edges and spectrum $\{1,3,\ldots,k-2\}$, giving $i(k)\le(k-1)/2$.
For a lower bound, first note that $1\in I(H)$ for every such $H$.
Indeed, for each edge $E$ and each $v\in E$, the set $E\setminus\{v\}$ is too small to be a cover, so some edge $F$ satisfies $E\cap F=\{v\}$.
Erd\H{o}s, Lov\'asz, and Shelah~\cite{EL} observed that $H$ also has two edges meeting in $\Omega(k/\log k)$ vertices.
Using a theorem of Deza~\cite{Deza}, Erd\H{o}s and Lov\'asz~\cite{EL} found a third intersection size, proving $i(k)\ge3$ for all sufficiently large $k$.
They further asked whether $i(k)$ tends to infinity.
The question was raised repeatedly by Erd\H{o}s~\cite{E79,E94d,E94s} and appears also in the book of Chung and Graham~\cite{CG}.

In a recent breakthrough, Buci\'c, Glock, and Sudakov~\cite{BGS} answered this question by showing that $i(k)=\Omega(\sqrt{k}/\log k)$.
They also remarked that obtaining a linear lower bound would be very interesting.
In this note, we come within a logarithmic factor of such a bound.

\begin{theorem}\label{cor:main}
The intersection spectrum of a $k$-uniform 3-chromatic intersecting hypergraph has size at least $\Omega(k/\log k)$.
\end{theorem}

The proof of Buci\'c, Glock, and Sudakov~\cite{BGS} relies on a density increment argument based on dependent random choice.
We take a rather different approach, using a random $3$-coloring to show that every such hypergraph contains exponentially many edges on polynomially many vertices.

\paragraph{Proof overview.}
Let $H$ be a $k$-uniform 3-chromatic intersecting hypergraph.
The lower bound on $m(k)$ given above yields $|E(H)|\ge 2^{k-1}$.
By the Ray-Chaudhuri--Wilson theorem (Theorem~\ref{thm:rw}), any $n$ vertices of $H$ contain at most $n^{|I(H)|}$ edges.
Thus, it suffices to find polynomially many vertices containing exponentially many edges.

Color the vertices independently and uniformly red, blue or green.
We will find a fixed set $J$ of at most $k^5$ vertices such that the blue and green vertices in $J$ together form a cover of $H$ with probability at least $1/2-o(1)$.
Since every cover contains an edge (as mentioned in the introduction) and each edge in $J$ avoids red with probability $(2/3)^k$, the union bound gives exponentially many edges in $J$.
Therefore, $J$ is the desired set.

We start with $J=\varnothing$ and enlarge it in $T=k^4$ steps.
For each coloring, we keep a list of edges.
At each step, if the blue and green vertices in $J$ fail to form a cover, we append one edge they miss to the list, allowing repetitions.
Since we seek a fixed set $J$ that works for many colorings, we add vertices that occur frequently in the recorded edges, averaging over all colorings.
We show that at most $k$ vertices are added per step on average, so $|J|\le kT=k^5$ at the end.

We next explain why this construction works.
Let $B_1$ be the set of blue and green vertices and $B_2$ the set of red and green vertices.
It suffices to show that with high probability at least one of $B_1\cap J$ and $B_2\cap J$ is a cover of $H$.
Indeed, by symmetry, this would imply that $B_1\cap J$ is a cover with probability at least $1/2-o(1)$.

Now, compare the list corresponding to a random coloring with the one corresponding to the coloring obtained by interchanging red and blue.
The second list records edges missed by the red and green vertices in the original coloring.
If neither $B_1\cap J$ nor $B_2\cap J$ is a cover at the end, both lists have length $T$, since $J$ only grows.
Consider an edge $E$ from the first list and an edge $F$ from the second.
The key observation is that $E$ and $F$ must meet outside $J$ as it stood at the earlier of the two steps.
Indeed, at that step, $E\cap J$ contains only red vertices and $F\cap J$ only blue ones.

For each vertex $v$, let $g_v(B_1)$ count the edges in the first list containing $v$ at steps when $v$ was still outside $J$, and let $f_v(B_2)$ count all edges in the second list containing $v$.
Let $Z$ be the sum of $g_v(B_1)f_v(B_2)$ over al vertices $v$.
Thus $Z$ counts, over all pairs of edges $E$ and $F$ from the first and second lists respectively, the total number of common vertices that were outside $J$ when $E$ was recorded.
In particular, by considering the pairs for which $E$ was recorded no later than $F$, the above observation gives
\begin{equation}\label{overviewZ}
 Z\ge \sum_{1\le i\le j\le T}1\ge \frac{T^2}{2}.
\end{equation}

On the other hand, we show that our construction ensures $\E g_v(B_1)\le 2$ for every $v$, and clearly $\sum_v\E f_v(B_2)\le kT$.
If the two lists were independent, we would immediately obtain $\E Z\le 2kT=o(T^2)$.
The main technical step is to show that, despite the dependence between the two lists, we still have $\E Z=O(kT^{5/3})=o(T^2)$.
This is achieved using Lemma~\ref{lem:coupling}.
By \eqref{overviewZ} and Markov's inequality, the probability that neither $B_1\cap J$ nor $B_2\cap J$ is a cover is therefore $o(1)$, as desired.

\section{Proof of the main result}\label{sec:proof}
Let $H$ be a $k$-uniform 3-chromatic intersecting hypergraph on vertex set $V$.
Color each vertex of $V$ independently and uniformly with one of the colors $1,2,3$.
For $i\in\{1,2,3\}$, let $B_i$ be the set of vertices whose color is different from $i$.
Each $B_i$ is a random subset of $V$ in which vertices are included independently with probability $2/3$, and $B_i\cup B_j=V$ whenever $i\ne j$.
For a function $f$ on the subsets of $V$ and $q\ge1$, write $\norm f_q=(\E|f(B_1)|^q)^{1/q}$.

\begin{lemma}\label{lem:coupling}
For any nonnegative functions $f,g$ on the subsets of $V$,
\[
 \E[f(B_1)g(B_2)]\le \norm f_{3/2}\norm g_{3/2}.
\]
\end{lemma}
\begin{proof}
We prove the inequality by induction on $|V|$.
When $V=\{v\}$, write $f(\{v\})=a^2$ and $f(\varnothing)=b^2$ with $a,b\ge0$.
For $B\subseteq V$, put $h(B):=\E[f(B_1)\mid B_2=B]$.
If $v\in B_2$, then its color is equally likely to be $1$ or $3$, so $h(B_2)=(a^2+b^2)/2$.
Otherwise, $v$ has color $2$ and $h(B_2)=a^2$.
Thus,
\[
 \norm f_{3/2}^3-\norm h_3^3
 =\left(\frac{2a^3+b^3}{3}\right)^2-\frac{(a^2+b^2)^3+4a^6}{12}
 =\frac{(a-b)^4(a^2+4ab+b^2)}{36}\ge0.
\]
Conditioning on $B_2$ and applying H\"older's inequality, we obtain
\begin{equation}\label{one-vertex}
    \E[f(B_1)g(B_2)]=\E[h(B_2)g(B_2)]\le\norm h_3\norm g_{3/2}\le \norm f_{3/2}\norm g_{3/2}.
\end{equation}

For larger $V$, fix $v\in V$ and put $U=V\setminus\{v\}$ and $A_i=B_i\cap U$ for $i=1,2$.
For each $A\subseteq U$, define
\[
 F(A):=\left(\frac13 f(A)^{3/2}+\frac23 f(A\cup\{v\})^{3/2}\right)^{2/3},
\]
and define $G$ analogously with $g$ in place of $f$.
Conditioning on the colors of all vertices in $U$ and applying the one-vertex inequality~\eqref{one-vertex} to the remaining vertex $v$, we obtain
\[
 \E[f(B_1)g(B_2)\mid A_1,A_2]\le F(A_1)G(A_2).
\]
Taking expectations and applying the induction hypothesis on $U$ gives
\[
 \E[f(B_1)g(B_2)]\le \E[F(A_1)G(A_2)]
 \le \norm F_{3/2}\norm G_{3/2}.
\]
Since $F(A_1)^{3/2}=\E[f(B_1)^{3/2}\mid A_1]$, taking expectations yields $\norm F_{3/2}=\norm f_{3/2}$.
Similarly, $\norm G_{3/2}=\norm g_{3/2}$, completing the proof.
\end{proof}

\begin{lemma}\label{lem:cover}
For every integer $T>0$, there is a set $J\subseteq V$ of size at most $kT$ such that
\[
 \Prob(B_1\cap J\text{ is a cover of }H)\ge \frac23-2k\left(\frac{2}{T}\right)^{1/3}.
\]
\end{lemma}
\begin{proof}
Fix an ordering of the edges of $H$ and put $J_1=\varnothing$.
Given $J_i$ with $1\le i\le T$, define $E_i(S)$ for $S\subseteq V$ to be the first edge disjoint from $S\cap J_i$, or $\varnothing$ if no such edge exists.
Set
\[
 J_{i+1}:=\left\{v\in V:\sum_{j=1}^i\Prob\bigl(v\in E_j(B_1)\setminus J_j\bigr)\ge1\right\}.
\]
The sets $J_i$ are deterministic, and $J_1\subseteq\cdots\subseteq J_{T+1}$ since the sums defining them are nondecreasing.
By definition, 
\[
 |J_{T+1}|\le \sum_{v\in J_{T+1}}\sum_{j=1}^T\Prob\bigl(v\in E_j(B_1)\setminus J_j\bigr)\le \sum_{j=1}^T \sum_{v\in V}\Prob\bigl(v\in E_j(B_1)\setminus J_j\bigr)
 =\sum_{j=1}^T\E|E_j(B_1)\setminus J_j|
 \le kT.
\]
We claim that, for every $v\in V$,
\begin{equation}\label{eq:vertex}
 \sum_{j=1}^T\Prob\bigl(v\in E_j(B_1)\setminus J_j\bigr)\le 2.
\end{equation}
For $v\notin J_{T+1}$, the sum is less than one.
Otherwise, let $s$ be the first index for which $v\in J_{s+1}$.
Then, the sum of the first $s-1$ terms is less than one, the $s$th term is at most one, and all subsequent terms vanish since $v\in J_j$ for $j>s$.
This proves~\eqref{eq:vertex}.

For any $v\in V$ and $S\subseteq V$, put
\[
 f_v(S):=\bigl|\{1\le i\le T:v\in E_i(S)\}\bigr|,
 \qquad
 g_v(S):=\bigl|\{1\le i\le T:v\in E_i(S)\setminus J_i\}\bigr|.
\]
Clearly, $0\le g_v\le f_v\le T$.
By~\eqref{eq:vertex} and linearity of expectation,
\begin{equation}\label{gf}
 \E g_v(B_1)=\sum_{j=1}^T\Prob\bigl(v\in E_j(B_1)\setminus J_j\bigr)\le 2,
 \qquad
 \sum_{v\in V}\E f_v(B_1)=\sum_{j=1}^T\E|E_j(B_1)|\le kT.
\end{equation}

For $a\in\{1,2,3\}$, let $D_a$ be the event that $B_a\cap J_{T+1}$ is not a cover of $H$.
For each vertex $v$, the product $g_v(B_1)f_v(B_2)$ counts the ordered pairs $(i,j)$ for which $v$ belongs to both $E_i(B_1)\setminus J_i$ and $E_j(B_2)$.
Summing over $v$ gives
\begin{equation}\label{Z}
 Z:=\sum_{v\in V}g_v(B_1)f_v(B_2) =\sum_{i,j=1}^T \bigl|(E_i(B_1)\setminus J_i)\cap E_j(B_2)\bigr|.
\end{equation}
When $D_1\cap D_2$ happens, each of $B_1\cap J_{T+1}$ and $B_2\cap J_{T+1}$ misses at least one edge.
Since $J_i\subseteq J_{T+1}$ for all $i$, the sets $E_i(B_1)$ and $E_j(B_2)$ are edges for every $i,j$, and hence $E_i(B_1)\cap E_j(B_2)$ is nonempty.
We claim that $(E_i(B_1)\setminus J_i)\cap E_j(B_2)$ is nonempty for any $i\le j$. It suffices to show that $E_i(B_1)\cap J_i\cap E_j(B_2)$ is empty.
By definition, any vertex in $E_i(B_1)\cap J_i$ does not lie in $B_1$, and any vertex in $E_j(B_2)\cap J_i$ does not lie in $B_2$, as $J_i\subseteq J_j$.
Since $B_1\cup B_2=V$, we complete the proof of the claim.
It follows from \eqref{Z} that
$$Z\ge\sum_{1\le i\le j\le T} 1\ge \frac{T^2}{2}.$$
Therefore, Markov's inequality gives
\begin{equation}\label{D1D2}
    \Prob(D_1\cap D_2)\le \Prob\left(Z\ge \frac{T^2}{2}\right)\le \frac{2}{T^2}\E Z.
\end{equation}

To bound $\E Z$, note that $\norm {f_v}_{3/2}\le T^{1/3}(\E {f_v}(B_1))^{2/3}$ and $\norm {g_v}_{3/2}\le T^{1/3}(\E {g_v}(B_1))^{2/3}$, since $g_v\le f_v\le T$.
Applying Lemma~\ref{lem:coupling} to $g_v$ and $f_v$ for each $v$, we obtain
\begin{align*}
 \E Z
 =\sum_{v\in V}\E[g_v(B_1)f_v(B_2)]
 \le \sum_{v\in V}\norm{g_v}_{3/2}\norm{f_v}_{3/2}
 \le T^{2/3}\sum_{v\in V}\bigl(\E g_v(B_1)\bigr)^{2/3}\bigl(\E f_v(B_1)\bigr)^{2/3}.
\end{align*}
By \eqref{gf} and $g_v\le f_v$,
\[
 \bigl(\E g_v(B_1)\bigr)^{2/3}
 \le 2^{1/3}\bigl(\E f_v(B_1)\bigr)^{1/3}.
\]
Thus, we derive
\begin{equation}\label{EZ}
 \E Z \le 2^{1/3}T^{2/3}\sum_{v\in V}\E f_v(B_1) \le 2^{1/3}kT^{5/3},
\end{equation}
where the last inequality follows from \eqref{gf}.

Let $N$ be the number of events among $D_1,D_2,D_3$ that occur.
Then $\binom N2$ counts the unordered pairs of events that occur together.
By symmetry, $\E N=3\Prob(D_1)$ and $\E\binom N2=3\Prob(D_1\cap D_2)$.
By \eqref{D1D2}, \eqref{EZ}, and the fact that $N\le1+\binom N2$, we deduce
\[
 3\Prob(D_1)\le 1+3\Prob(D_1\cap D_2)
 \le 1+\frac{6}{T^2}\E Z\le 1+6k\left(\frac2T\right)^{1/3}.
\]
Taking the complement gives the desired bound.
\end{proof}

We finish the proof using the following classical intersection theorem.

\begin{theorem}[Ray-Chaudhuri--Wilson {\cite[Theorem~3]{RW}}]\label{thm:rw}
Let $\F$ be a family of $k$-subsets of an $n$-element set, and let $L\subseteq\{0,\ldots,k-1\}$.
If $|E\cap F|\in L$ for all distinct $E,F\in\F$, then
\[
 |\F|\le\binom{n}{|L|}.
\]
\end{theorem}

\begin{proof}[Proof of Theorem~\ref{cor:main}]
Taking $T=k^4$ in Lemma~\ref{lem:cover} gives a set $J$ of at most $k^5$ vertices such that $B_1\cap J$ is a cover with probability at least $1/2$ for sufficiently large $k$.
As observed in Section~\ref{sec:intro}, every cover of $H$ contains an edge.
Thus, by the union bound,
\begin{equation}\label{edge-count}
  \frac12\le\Prob(B_1\cap J\text{ contains an edge of }H)
 \le \left(\frac{2}{3}\right)^k|H[J]|,
\end{equation}
where $H[J]$ denotes the family of edges contained in $J$.
Applying Theorem~\ref{thm:rw} to $H[J]$ with $L=I(H)$ gives
\[
 \frac12\left(\frac{3}{2}\right)^k\le |H[J]|\le\binom{|J|}{|I(H)|}\le k^{5|I(H)|}.
\]
It follows that $|I(H)|=\Omega(k/\log k)$.
\end{proof}

\begin{remark}
We mention that the proof of Lemma~\ref{lem:cover} does not use the assumption that $H$ is not $2$-colorable.
Moreover, the constant $2/3$ is best possible in this generality.
Indeed, consider a $k$-uniform sunflower with more than $kT$ edges and core $\{v\}$.
For any set $J$ of at most $kT$ vertices, some edge of $H$ meets $J$ only possibly in $v$.
Thus, $B_1\cap J$ can be a cover only if $v\in B_1$, which occurs with probability $2/3$.
\end{remark}

\section*{Acknowledgments}
The author would like to thank Tuan Tran for introducing this problem during his course on extremal combinatorics in 2025.

\section*{Statement on AI}
The proofs were developed with substantial contributions from ChatGPT 5.6 and ChatGPT 6.3.
GPT first obtained a much more complicated proof via arithmetic tensor geometry.
In the present proof, the ideas of iteratively enlarging $J$ and deriving~\eqref{edge-count} were by the author, inspired by Huy Tuan Pham's course at a summer school at NUS. The complete proof was by GPT. The author simplified and rewrote the proof.

\end{document}